\documentclass[11pt,reqno]{amsart}
\usepackage[T1]{fontenc}
\usepackage{amsmath,amssymb,amsthm,mathrsfs}
\usepackage[margin=3.2cm]{geometry}
\usepackage{hyperref}
\usepackage{xurl}

\newcommand\bT{{\mathbb T}}
\newcommand\cC{{\mathcal C}}
\newcommand\cO{{\mathcal O}}
\newcommand\cF{{\mathcal F}}
\newcommand\cG{{\mathcal G}}
\DeclareMathOperator{\Rep}{Rep}
\DeclareMathOperator{\Hilb}{Hilb}
\DeclareMathOperator{\Nat}{Nat}
\DeclareMathOperator{\Gr}{Gr}

\theoremstyle{plain}
\newtheorem{thmA}{Theorem}

\newtheorem{corA}[thmA]{Corollary}
\theoremstyle{definition}
\newtheorem{problem}{Problem}
\theoremstyle{remark}
\newtheorem{rem}{Remark}

\begin{document}

\title[A direct construction of the KLF equivalence]
{A direct construction of the Kazhdan--Lusztig--Finkelberg equivalence}

\author[S.~Ciamprone]{Sergio Ciamprone}
\author[M.V.~Giannone]{Marco Valerio Giannone}
\author[C.~Pinzari]{Claudia Pinzari}
\address{Dipartimento di Matematica, Sapienza Universit\`a di Roma,
P.le Aldo Moro 5, 00185 Roma, Italy}
\email{
 sergiociamprone@gmail.com\\ 
marcov89@gmail.com \\ pinzari@mat.uniroma1.it}

%%\thanks{Dedicated to the memory of Sergio Doplicher and John E. Roberts.}


\begin{abstract}
We announce a direct, operator-algebraic construction of a unitary modular
tensor category structure on the module category of the affine vertex operator
algebra $V_{\mathfrak{g}_k}$, for every complex simple Lie algebra
$\mathfrak{g}$ and every positive integer level $k$, braided tensor equivalent
to the quantum group fusion category $\cC(\mathfrak{g},q,\ell)$. The
construction is carried out within the Doplicher--Roberts duality program for
the Wess--Zumino--Witten model, treats simply-laced and non-simply-laced types
uniformly, covers the positive integer levels left open by Finkelberg's
argument, and uses neither the Knizhnik--Zamolodchikov equations nor the
Verlinde formula. Along the way we settle problems of Galindo, Kirillov and
Frenkel--Zhu, and answer a question of Huang. Complete proofs will appear in
\cite{P1}; the two abstract uniqueness theorems on which the global
comparison rests are proved in \cite{P2}.
\end{abstract}

\maketitle

 \centerline{\small\it Dedicated to the memory of Sergio Doplicher and John E. Roberts}

%% ---------------------------------------------------------------------
\section{Introduction}
%% ---------------------------------------------------------------------

Let $\mathfrak{g}$ be a finite-dimensional complex simple Lie algebra and $k$ a
positive integer, the \emph{physical level}. Let $d$ be the ratio of the squared
lengths of the long to the short roots ($d=1$ for simply-laced types, $d=2$ for
types $B,C,F$, $d=3$ for $G_2$), and let
$\ell=d(k+\check h)$ be the \emph{shifted level}, $\check h$ the dual Coxeter
number of $\mathfrak{g}$.

The equivalence between the semisimple braided tensor category
$\tilde{\cO}_\ell$ attached to an affine Lie algebra at a positive integer level
and the fusion category $\cC(\mathfrak{g},q,\ell)$ of the corresponding quantum
group at a root of unity is known as the Kazhdan--Lusztig--Finkelberg (KLF)
theorem. Its existing proof is distributed over several distinct algebraic and
geometric settings and across both positive integer and negative shifted levels:
Kazhdan and Lusztig constructed braided tensor structures on the non-semisimple
categories $\cO_{-\ell}$ at negative rational shifted levels and proved their
rigidity \cite{KLseries}; Finkelberg, following the algebraic-geometric approach
of Beilinson, Feigin and Mazur \cite{BFM}, constructed a functor from
$\tilde{\cO}_\ell$ to a semisimple subquotient of a Kazhdan--Lusztig category at
the opposite shifted level \cite{Finkelberg}; tensoriality of that functor
required the fusion rules and the Verlinde formula, established by Faltings and
Teleman \cite{Faltings,Teleman}, together with rigidity of $\cO_{-\ell}$
\cite{Finkelberg_erratum}.

This architecture has two structural consequences. Because the Kazhdan--Lusztig
construction does not apply at certain negative rational shifted levels,
Finkelberg's equivalence, and with it the proof of rigidity of
$\tilde{\cO}_\ell$, does not cover $E_6$ and $E_7$ at $k=1$ and $E_8$ at
$k=1,2$. And an explicit extension of the Kazhdan--Lusztig construction to
non-simply-laced types is hard to locate in the literature, owing to the greater
complexity of the Knizhnik--Zamolodchikov (KZ) equations; the uniform lower
bound on $\ell$ needed for rigidity of $\cO_{-\ell}$ leaves the low levels
$k\le 2$ requiring case-by-case study \cite{Finkelberg,Finkelberg_erratum}.

The need for a direct connection between affine Lie algebra module categories at
positive integer levels and quantum groups has accordingly been raised.
Huang in particular has explained in detail the history of
Finkelberg's theorem and the interest of a proof bypassing the negative shifted
levels \cite{Huang2018}. The interest extends beyond the case at hand: there are
conjectural equivalences between braided tensor categories of modules for other
vertex operator algebras and categories of quantum group modules for which no
Kazhdan--Lusztig category is available, and for which the route through negative
shifted levels is therefore unavailable.

We announce here such a direct construction. We start from Wenzl's intrinsic
realization of $\cC(\mathfrak{g},q,\ell)$, available for all Lie types and all
positive integer levels and uniform in the simply-laced and non-simply-laced
cases \cite{Wenzl}, and we work throughout in an operator-algebraic framework in
which unitarity and $C^*$-structures, with unitary representations of the braid
group, play the primary role. The construction is self-contained; it circumvents
the dependence on the Verlinde formula and the passage to negative levels, and
it derives rigidity of the resulting categories from the equivalence itself,
thereby rendering the boundary cases uniformly accessible.

The construction announced here is carried out in full in the long version
\cite{P1}. Theorem~\ref{thm:E} and Corollary~\ref{cor:F} give, for every
complex simple Lie algebra $\mathfrak{g}$ and every positive integer level $k$, a
unitary modular tensor category structure on $\Rep(V_{\mathfrak{g}_k})$ together
with a braided tensor equivalence with the quantum group fusion category
$\cC(\mathfrak{g},q,\ell)$. This is an explicit and self-contained proof of the
Kazhdan--Lusztig--Finkelberg equivalence, the exceptional boundary cases
included, and it does not depend on \cite{P2}.

The comparison with the structure of Huang and Lepowsky is carried out in
Theorem~\ref{thm:G}, also proved in \cite{P1}. For all Lie types the two
structures have the same tensor product bifunctor, and the ribbon is preserved
on all objects; the braiding and the associator are identified on the pairs and
the triples in which the fundamental representation occurs.
Theorem~\ref{thm:H} extends the identification of the braiding and the
associator to all objects, in the Lie types $A$, $B$, $C$, $D$ and $G_2$; its proof rests on two abstract
uniqueness theorems for braided tensor structures, and on the type-by-type
verification of braid group duality that determines that range of Lie types,
both proved in the companion paper \cite{P2}. Theorem~\ref{thm:H} is therefore
an extension of the results proved in \cite{P1}, not a part of them.

An expository account of the circle of ideas is given in \cite{pinzari_survey}.

%% ---------------------------------------------------------------------
\section{The problems}\label{sec:problems}
%% ---------------------------------------------------------------------

Our framework meets several long-standing problems, which we state here;
the original formulations are reproduced in \cite{P1}.

\begin{problem}[Doplicher--Roberts, Sect.~7 of \cite{DR}]\label{pb:DR}
Whether the duality theory for compact groups of \cite{DR1} extends to strict
braided monoidal $C^*$-categories in place of symmetric ones, and what class of
compact group-like objects arises in that way.
\end{problem}

This was the original motivation for our work. In high dimensions the
Doplicher--Roberts theorem characterizes the category of localizable charges as
the representation category of a unique compact group; a closely related result
was obtained independently by Deligne for affine group schemes over a field
\cite{Deligne}. In low dimensions the statistical dimension may be
non-integral, so no compact group can play that role, while the braid group
appears naturally.

\begin{problem}[Moore--Seiberg, Sect.~9 of \cite{Moore-Seiberg2}]\label{pb:MS}
To understand chiral algebras of conformal field theory as a generalization of
quantum groups.
\end{problem}

\begin{problem}[Kirillov, Remark~10.7 of \cite{Kirillov3}]\label{pb:K}
Whether the Hermitian form Kirillov defined on the Beilinson--Feigin--Mazur
category $\tilde{\cO}_\ell$ at positive integer levels is positive definite, in
parallel with the forms he had defined on the quantum group fusion category
$\cC(\mathfrak{g},q,\ell)$ \cite{Kirillov}.
\end{problem}

The quantum group case was settled by Wenzl \cite{Wenzl}; the affine Lie algebra
case, to our knowledge, remained open.

\begin{problem}[Frenkel--Zhu, \cite{Frenkel_Zhu}]\label{pb:FZ}
To associate, in the setting of vertex operator algebras, a quasi-triangular
quasi-Hopf algebra with a vertex operator algebra having the same tensor
category of representations.
\end{problem}

\begin{problem}[Huang, Problem~4.4 of \cite{Huang2018}]\label{pb:H}
To find a direct construction of the KLF equivalence not using the
Kazhdan--Lusztig equivalence, covering all cases including $\mathfrak{g}=E_8$ at
$k=2$.
\end{problem}

\begin{problem}[Galindo, \cite{Gal}]\label{pb:G}
Whether a fusion category can admit more than one unitary structure making it
into a unitary tensor category.
\end{problem}

%% ---------------------------------------------------------------------
\section{Setup}
%% ---------------------------------------------------------------------

Let $U_q(\mathfrak{g})$ be the Drinfeld--Jimbo quantum group specialized at the
root of unity $q=e^{i\pi/\ell}$, with $\ell$ a positive integer divisible by
$d$ and $\ell/d$ larger than $\check h$, and let $\cC(\mathfrak{g},q,\ell)$ be
the associated fusion category; the level $k$ is defined by
$\ell=d(\check h+k)$.

We follow the setup of \cite{Wenzl}, which applies to all simple Lie algebras.
The fundamental representation $V$ of $\mathfrak{g}$ is defined there for each
Lie type; we write $V$ also for its quantized counterpart and for the associated
object of $\cC(\mathfrak{g},q,\ell)$. The minimal level for which $V$ lies in the
Weyl alcove is $k=1$ for all types $\mathfrak{g}\neq E_8$ and $k=2$ for
$\mathfrak{g}=E_8$; accordingly we assume throughout $k\ge1$ for
$\mathfrak{g}\neq E_8$ and $k\ge2$ for $\mathfrak{g}=E_8$. The case
$\mathfrak{g}=E_8$, $k=1$ yields a trivial pointed braided category, and is the
only such case. The sole exception to these constraints is Theorem~\ref{thm:H}.

By the main result of \cite{Wenzl}, $\cC(\mathfrak{g},q,\ell)$ is a unitary
ribbon braided rigid tensor category with a natural unitary representation of
the braid group.

We write $\Rep(V_{\mathfrak{g}_k})$ for the module category of the affine vertex
operator algebra $V_{\mathfrak{g}_k}$ at positive integer level $k$
\cite{Frenkel_Zhu}, and $A(V_{\mathfrak{g}_k})$ for its Zhu algebra \cite{Zhu}.

%% ---------------------------------------------------------------------
\section{Main results}
%% ---------------------------------------------------------------------

\subsection{Unitarizability: the Kirillov and Galindo problems}

Using general Tannakian methods for weak quasi-Hopf algebras we obtain a
unitarizability criterion for braided tensor categories. Its first consequence
is the solution of Problem~\ref{pb:K}; the proof combines the criterion with
Finkelberg's theorem \cite{Finkelberg,Finkelberg_erratum} and Wenzl's unitarity
result for $\cC(\mathfrak{g},q,\ell)$ \cite{Wenzl}.

\begin{thmA}\label{thm:A}
Under the same assumptions as in Finkelberg's theorem, $\tilde{\cO}_\ell$
becomes a unitary modular fusion category with Kirillov's Hermitian structure.
\end{thmA}

The same criterion yields the first positive answer to Problem~\ref{pb:G} for a
wide class of tensor categories with possibly infinitely many simple objects. Our proof was
first presented in the seminar talk \cite{P_talk} and appeared in
arXiv:2101.10016\,v1, the first version of \cite{P1}.
Another proof has been given by Reutter by different methods \cite{Reutter}.

\begin{thmA}\label{thm:B}
Let $\cC_1$ and $\cC_2$ be tensor equivalent $C^*$-tensor categories endowed
with an integral weak dimension function (e.g.\ they are finite semisimple
tensor categories). Then $\cC_1$ and $\cC_2$ are also unitarily tensor
equivalent.
\end{thmA}

These theorems are of interest especially in view of the fact that the abstract
criterion on which they rely uses only the choice of an integral weak dimension
function on the affine Lie algebra fusion category. Such a function is naturally
available, given by representations of $\mathfrak{g}$, and no further inner
structure is needed beyond the two cited theorems. Theorem~\ref{thm:A} is in
this sense a motivation to refine the Tannakian methods compatibly with the
inner structure of the categories, which is what the remaining results do.

\subsection{The weak Hopf algebras $A_W(\mathfrak{g},q,\ell)$}

Starting from \cite{Wenzl} one has a strict braided tensor category
$\tilde{\cG}_q$ whose objects are the fusion tensor powers of $V$, an embedding
full functor $\tilde{\cG}_q\to\cC(\mathfrak{g},q,\ell)$ realizing an
equivalence, and Wenzl's natural linear functor
$W:\tilde{\cG}_q\to\Hilb$.

In \cite{P1} we introduce a notion of \emph{weak Hopf algebra} with a Tannakian
characterization by weak tensor functors in the semisimple case, and, motivated
by the Hermitian structure of $U_q(\mathfrak{g})$ at $q=e^{i\pi/\ell}$, we construct a
  specialization of Drinfeld's coboundary matrix $\overline R$
\cite{Drinfeld_quasi_hopf}. We introduce a notion of \emph{compatible unitary coboundary weak
quasi-Hopf algebra} that axiomatizes our structure. The following construction is new for all Lie types and
levels; for $\mathfrak{g}=\mathfrak{sl}_N$ it recovers the examples of
\cite{CP}, by different methods and without using the fusion rules.

\begin{thmA}\label{thm:C}
Wenzl's functor $W$ admits a natural weak tensor structure making
$A_W(\mathfrak{g},q,\ell):=\Nat(W)$ into a unitary coboundary weak Hopf
$C^*$-algebra with $\Omega$-involution and ribbon tensor structure compatible
with $\cC(\mathfrak{g},q,\ell)$, and with antipode of Kac type. There is a
natural epimorphism of $^*$-algebras
$$\pi: U_q(\mathfrak{g})\to A_W(\mathfrak{g},q,\ell)$$
with support the simple representations of $U_q(\mathfrak{g})$ in the Weyl
alcove $\Lambda^+(q)$, satisfying
$$P\,\pi\otimes\pi(\Delta^U(a))=\Delta(\pi(a))=\pi\otimes\pi(\Delta^U(a))\,P,
\qquad P=\Delta(I).$$
The unitary coboundary matrix $\overline R^{A_W(\mathfrak{g},q,\ell)}$ arises
from the (non-semisimple) Hermitian coboundary matrix $\overline R^U$ for
$U_q(\mathfrak{g})$ through Tannakian reconstruction via
$$\overline R^{A_W(\mathfrak{g},q,\ell)}
=\pi\otimes\pi(\overline R^U)\,\Delta(I),$$
and this is a $2$-cocycle for $A_W(\mathfrak{g},q,\ell)$. A similar relation
holds for the corresponding $R$-matrices.
\end{thmA}

These algebras are the solution of Problem~\ref{pb:DR} for the braided tensor
categories associated with the WZW model, by Corollary~\ref{cor:F} and
Theorem~\ref{thm:G} below. We note that establishing the stated properties for
$A_W(\mathfrak{g},q,\ell)$ is not immediately linked to the properties of
$U_q(\mathfrak{g})$, because the ideal of that algebra defining
$A_W(\mathfrak{g},q,\ell)$ is not a co-ideal.

\subsection{Classification in type $A$}

Our first application of the weak Hopf algebras $A_W(\mathfrak{sl}_N,q,\ell)$ is
an equivalence between fusion categories in type $A$, obtained by classifying
ribbon fusion categories with the same fusion rules as
$\cC(\mathfrak{sl}_N,q,\ell)$ by their ribbon structure. We write $R_{N,\ell}$
for the Grothendieck ring of $\cC(\mathfrak{sl}_N,q,\ell)$. To cover the fusion
categories of vertex operator algebras, which are not inherently unitary, we
replace unitarity by the weaker condition of pseudo-unitarity.

\begin{thmA}\label{thm:D}
Let $\cC$ and $\cC'$ be pseudo-unitary ribbon fusion categories with ribbon
structures $\theta$ and $\theta'$, assumed positive for $N$ even, and with based
Grothendieck rings isomorphic to $R_{N,\ell}$, $N+1\le\ell<\infty$. Let
$f:\Gr(\cC)\to\Gr(\cC')$ be a based ring isomorphism such that for each
irreducible $\rho\in\cC$ one has $\theta'_{\rho'}=\theta_\rho$, where $\rho'$ is
an irreducible of $\cC'$ in the class of $f[\rho]$. Then there is an equivalence
of ribbon braided tensor categories $\cF:\cC\to\cC'$ inducing $f$. If the
categories are unitary, $\cF$ may be chosen unitary.
\end{thmA}

The result rests on Kazhdan--Wenzl theory \cite{KW}; the main conceptual step is
the extension to our weak Hopf algebras of an analogous result of Neshveyev and
Yamashita for compact quantum groups \cite{NY_twisting}. It is noteworthy that
their arguments extend to our case, since our algebras are not co-associative in the
strict sense; this supports the view that their failure of co-associativity is
limited. In particular Theorem~\ref{thm:D} gives an alternative proof of the KLF
theorem in type $A$, with information on the structure of the equivalence.

\subsection{The Zhu algebra and the KLF equivalence}

To connect with the vertex operator algebra fusion category we prove an analogue
of the Drinfeld--Kohno theorem leaving the structure of compatible unitary
coboundary weak quasi-Hopf algebra invariant, and apply it to
$A_W(\mathfrak{g},q,\ell)$ along Wenzl's continuous de-quantization curve
\cite{Wenzl}. The following solves Problem~\ref{pb:FZ} for affine vertex
operator algebras at positive integer levels, and has its roots in
Problem~\ref{pb:MS}.

\begin{thmA}\label{thm:E}
With $q=e^{i\pi/\ell}$, $\ell=d(\check h+k)$:
\begin{itemize}
\item[(a)] the Zhu algebra $A(V_{\mathfrak{g}_k})$ admits a canonical structure
of compatible unitary coboundary weak quasi-Hopf $C^*$-algebra. Its $C^*$
structure, regarded as a quotient of $U(\mathfrak{g})$, is induced by the
classical compact real form of $\mathfrak{g}$. The weak quasi-bialgebra
structure is induced by a weak quasi-tensor structure $(F_0,G_0)$ for Zhu's
forgetful $^*$-functor
$$Z:\Rep(A(V_{\mathfrak{g}_k}))\to\Hilb$$
obtained via a natural isomorphism with Wenzl's functor $W$ and a Drinfeld
twist. More precisely, the triple $(Z,F_0,G_0)$, enriched over Hilbert spaces,
is obtained by transferring the untwisted structure of
$A_W(\mathfrak{g},q,\ell)$ via the Drinfeld--Kohno theorem and Wenzl's
continuous path on the arc $\bT_{q,1}$ joining $q$ to $1$ clockwise through
Kashiwara--Lusztig specialized canonical bases: there are an isomorphism $\phi$
and a twist $T$ with
$$A(V_{\mathfrak{g}_k})\simeq^{\phi}\bigl(A_W(\mathfrak{g},q,\ell)\bigr)_T.$$
\item[(b)] The structure in (a) satisfies the strong unitarity property
$F_0^*=G_0$ on the pairs $(V_\lambda,V)$ and $(V,V_\lambda)$, where $V_\lambda$
is a simple representation and $V$ the fundamental one.
\end{itemize}
\end{thmA}

\begin{corA}\label{cor:F}
For every complex simple Lie algebra $\mathfrak{g}$ and all positive integer
levels $k$ (with $k\ge2$ for $\mathfrak{g}=E_8$), the linear category
$\Rep(V_{\mathfrak{g}_k})$ becomes a unitary modular tensor category
$\Rep_{\mathrm T}(V_{\mathfrak{g}_k})$ with the structure induced by Zhu's
linear equivalence
$$Z:\Rep(V_{\mathfrak{g}_k})\to\Rep_{\mathrm T}(A(V_{\mathfrak{g}_k})),$$
where the target carries the unitary modular fusion category structure induced
by the structure of $A(V_{\mathfrak{g}_k})$ of Theorem~\ref{thm:E}\,(a) via the
Drinfeld twist $T$ and Wenzl's curve. These constructions give unitary ribbon
braided tensor equivalences
$$\Rep_{\mathrm T}(V_{\mathfrak{g}_k})\xrightarrow{\ Z\ }
\Rep_{\mathrm T}(A(V_{\mathfrak{g}_k}))\longrightarrow
\Rep(A_W(\mathfrak{g},q,\ell))\longrightarrow\cC(\mathfrak{g},q,\ell).$$
\end{corA}

Corollary~\ref{cor:F} gives a self-contained unitary rigid ribbon braided tensor
structure on $\Rep(V_{\mathfrak{g}_k})$ for all Lie types and levels, equivalent
to the quantum group fusion category by direct construction, treating
simply-laced and non-simply-laced types uniformly. It uses neither the KZ
equations, nor the Verlinde formula for rigidity.

\subsection{Comparison with the Huang--Lepowsky structure}

Let $\Rep_{\mathrm{HL}}(V_{\mathfrak{g}_k})$ denote $\Rep(V_{\mathfrak{g}_k})$
with the ribbon braided tensor structure of Huang and Lepowsky
\cite{HL_tensor_products_of_modules,Huang_LepowskiI,Huang1,Huang2}. The
following is our answer to Problem~\ref{pb:H}.

\begin{thmA}\label{thm:G}
We have:
\begin{itemize}
\item[(a)] $\Rep(A(V_{\mathfrak{g}_k}))$ admits a natural structure of rigid
ribbon braided tensor category $\Rep_{\mathrm{HL}}(A(V_{\mathfrak{g}_k}))$
obtained by transporting the Huang--Lepowsky structure, in such a way that Zhu's
linear equivalence
$Z:\Rep_{\mathrm{HL}}(V_{\mathfrak{g}_k})\to
\Rep_{\mathrm{HL}}(A(V_{\mathfrak{g}_k}))$
becomes a ribbon braided tensor equivalence.
\item[(b)] Let $A(V_{\mathfrak{g}_k})$ carry the twisted structure of
Theorem~\ref{thm:E}\,(a) and let $\Rep_{\mathrm T}(A(V_{\mathfrak{g}_k}))$ carry
the corresponding unitary rigid ribbon braided tensor structure. Then
$Z:\Rep_{\mathrm{HL}}(V_{\mathfrak{g}_k})\to
\Rep_{\mathrm T}(A(V_{\mathfrak{g}_k}))$
preserves the ribbon for all objects. Moreover
$\Rep_{\mathrm T}(A(V_{\mathfrak{g}_k}))$ and
$\Rep_{\mathrm{HL}}(A(V_{\mathfrak{g}_k}))$ have the same tensor product
bifunctor, and the equivalence structure maps of $Z$ satisfy the braided tensor
equivalence equations for the braid morphisms on the pairs $(V_\lambda,V)$ and
$(V,V_\lambda)$, and for the associativity morphisms on the triples
$$(V_\lambda,V,V),\qquad (V,V_\lambda,V),\qquad (V,V,V_\lambda),$$
with $V_\lambda$ an arbitrary irreducible object.
\end{itemize}
\end{thmA}

The identification in part~(b) concerns the objects involving tensor products
with the fundamental representation. The following result extends it to all
objects, for the Lie types in which the required braid group duality property is
available.

\begin{thmA}\label{thm:H}
If $\mathfrak{g}$ is of type $A$, $B$, $C$, $D$ or $G_2$, then Zhu's
equivalence in part~(b) of Theorem~\ref{thm:G} is a ribbon braided tensor
equivalence, and the composition
$$\Rep_{\mathrm{HL}}(V_{\mathfrak{g}_k})\xrightarrow{\ Z\ }
\Rep_{\mathrm T}(A(V_{\mathfrak{g}_k}))\longrightarrow
\Rep(A_W(\mathfrak{g},q,\ell))\longrightarrow\cC(\mathfrak{g},q,\ell)$$
is a ribbon braided tensor equivalence.
\end{thmA}

Theorems~\ref{thm:G} and~\ref{thm:H} thus give an alternative construction of
the Huang--Lepowsky braided tensor structure bypassing the analytic monodromy of the
KZ equations and the Verlinde formula, and, through the known rigidity of the
quantum group fusion category, a new direct proof of rigidity of the
Huang--Lepowsky category.

\begin{rem}\label{rem:gui}
Unitarity results for module categories of unitary affine vertex operator
algebras at positive integer levels have also been obtained, independently and
by different methods working directly on modules, by B.~Gui
\cite{GuiI,GuiII}. Our results in this direction were obtained independently;
they first appeared in arXiv:2101.10016\,v1, the first version of \cite{P1}. 
\end{rem}

%% ---------------------------------------------------------------------
\section{Strategy of proof}\label{sec:strategy}
%% ---------------------------------------------------------------------

The construction proceeds in the direction opposite to the historical one: it
starts on the quantum group side, where rigidity, fusion rules and the ribbon
braided structure are available, and benefits from the simpler finite-dimensional setting, as compared with the
vertex operator algebra case; see \cite{P1} for references to the original
papers. It proceeds by transporting the whole
structure to the vertex operator algebra side, rather than constructing a
functor between two categories whose structures are established separately.

\emph{Step 1: a global quantum gauge group.} We are led to ask whether rigidity
on the conformal field theory side, and in particular for
$V_{\mathfrak{g}_k}$, can be explained by an equivalence with a category of
representations of a semisimple quantum gauge group in the sense of the
Doplicher--Roberts program. A difference with Drinfeld's setting is that our
braided categories, and in particular the quantum group fusion category, are not
given from the start with a fibre functor to vector spaces. The route out is
Wenzl's linear functor $W$, on which we construct a weak tensor structure, that is, a weak quasi-tensor structure compatible
with the associativity morphisms; the
resulting $A_W(\mathfrak{g},q,\ell)=\Nat(W)$ is a weak Hopf algebra in the sense defined by the weak tensor property of $W$. This algebra plays the role of the
Doplicher--Roberts compact group in the braided setting
(Theorem~\ref{thm:C}). This continues a program initiated by Mack and Schomerus,
who introduced weak quasi-Hopf algebras (structures defined by a weak quasi-tensor functor not necessarily compatible with the associativity morphisms) as a quantum analogue of
Doplicher--Roberts compact groups and implemented them for $\mathfrak{sl}_2$
\cite{MS1,Schomerus}, and taken up for $U_q(\mathfrak{sl}_N)$ in \cite{CP}.

\emph{Step 2: a categorical characterization.} The class of unitary coboundary
weak (quasi-)Hopf algebras admits a categorical characterization which
simplifies its axiomatic description considerably. In the symmetric case with a
unitary fibre functor to Hilbert spaces it reduces precisely to the requirement
that the functor be symmetric --- the constraint that determines the fibre
functor uniquely in Doplicher--Roberts duality. In the braided case it requires
a weak quasi-tensor structure implemented by   fibre maps
$F_{\rho,\sigma}$ respecting the coboundary symmetries of source and target.
Since the only coboundary symmetry on Hilbert spaces is the permutation
symmetry, and since the coboundary symmetry of a braided tensor category is the
braiding multiplied by a $2$-coboundary coming from a square root of the ribbon
element, in the case where the fibre maps $F_{\rho,\sigma}$  are coisometric,
this forces the braided symmetry to be the permutation symmetry
modified by that square root. The correspondence underlying the second of these
facts is established for generalised coboundaries in \cite[Sect.~27]{P1},
extending a theorem of Deligne; we refer there for the precise statement and for
references. Formulas of this shape govern the braiding in
categories arising from conformal field theory, where it is traditionally
obtained from the monodromy of the KZ equations; our framework produces it
independently, by constructing a unitary structure making $F_{\rho,\sigma}$ coisometric.
This unitary structure corresponds to the classical real form of the simple Lie algebra,
and was originally inspired by an intuition we owe to Vaughan Jones, who spoke
in a lecture of a \emph{manifestly unitary} structure, in contrast with the
quantum group case.

\emph{Step 3: an obstruction, and the twist it forces.} In the quantum group
setting the $R$-matrix does not act diagonally on tensor products, so the
associated coboundary matrix does not act trivially; since that matrix induces
the unitary structure on fusion spaces \cite{Wenzl}, this structure measures the
deviation of the $R$-matrix from acting by the square roots of the ribbon
phases. We quantify this: because $A_W(\mathfrak{g},q,\ell)$ has weakly trivial
associator and $\cC(\mathfrak{g},q,\ell)$ has non-integral quantum dimensions,
the category is incompatible with the existence of coisometric fusion
projections $F_{\rho,\sigma}$. Extracting them by polar decomposition therefore necessarily twists
the weak Hopf algebra into a genuine weak quasi-Hopf algebra with $3$-coboundary
associator. This is what makes the weak quasi-Hopf setting unavoidable rather
than merely convenient.

\emph{Step 4: the transport.} An analytic Drinfeld twist, applied along Wenzl's
de-quantization curve, carries the structure of $A_W(\mathfrak{g},q,\ell)$ to
the Zhu algebra. Wenzl's curve gives an algebra isomorphism
$A_W(\mathfrak{g},q,\ell)\simeq A(V_{\mathfrak{g}_k})$; the twist transports
coproduct, associator, antipode, $R$-matrix and unitary structure, making the
Zhu algebra a unitary coboundary weak quasi-Hopf $C^*$-algebra with
$3$-coboundary associator (Theorem~\ref{thm:E}). Zhu's linear equivalence then
lifts the structure to $\Rep(V_{\mathfrak{g}_k})$, and rigidity descends from
the antipode of $A_W(\mathfrak{g},q,\ell)$ through the twist, with no appeal to
the Verlinde formula. In searching for the twist we were inspired by the
categorical framework for the Drinfeld--Kohno theorem of Neshveyev and Tuset
\cite{NT_KL}, although our twist appears to differ from theirs: it may be
regarded as a specialization at the root of unity, in an operator-algebraic
sense, of the original formal Drinfeld twist arising from a square root of the
coboundary matrix \cite{Drinfeld_quasi_hopf}.

A pivotal feature of the resulting structure is that it equips Zhu's minimum
energy functor with a canonical weak quasi-tensor structure $(F_0,G_0)$ in which
$F_0$ coincides with the restriction of the Huang--Lepowsky tensor product
structure map, while the twist forces $F_0$ to be coisometric on pairs involving the fundamental representation in one variable, and $G_0$ to be
its isometric adjoint.

\emph{Step 5: the comparison.} Part (b) of Theorem~\ref{thm:G} is a local
comparison, on triples involving the fundamental representation, between our
structure and the Huang--Lepowsky one; it builds on Wassermann's description of
the primary fields for the minimum energy functor in type $A$
\cite{Wassermann}, the Frenkel--Zhu fusion rules \cite{Frenkel_Zhu}, and
Toledano Laredo's analysis of the braided symmetry \cite{Toledano_laredo}.
Passing from local to global coincidence, Theorem~\ref{thm:H}, is where the two
abstract uniqueness theorems of \cite{P2} enter: by a cohomological reduction exploiting
the pentagon and hexagon equations, the global braided tensor structure is shown
to be determined by its values on a small family of special triples, directly
accessible in the application. The remaining hypothesis --- that the centralizer
algebras of the truncated tensor powers of $V$ in $\cC(\mathfrak{g},q,\ell)$ are
generated by the braid group representation --- is verified type by type in
Section~11 of \cite{P2}, using quantum Schur--Weyl duality in types $A$ and $C$
and more recent descriptions of the centralizer algebras of the vector
representation in types $B$, $D$ and $G_2$. This is the reason Theorem~\ref{thm:H} is
currently stated for the classical types and $G_2$.

The comparison between the two full braided tensor structures in the remaining $E$
and $F$ cases raises interesting questions. For these Lie types the local comparison of Theorem~\ref{thm:G} holds
as it does for all the other types; what remains open there is the passage from
local to global, which rests on the braid group generating property. Should that
property fail, these cases are natural candidates for an analysis by methods of
quantum quotient spaces, in analogy with the results of \cite{PR1}, \cite{PR2}
for compact quantum groups.
 
\section*{Use of generative artificial intelligence}

This note carries the present declaration,
drawn up with the GAIDeT Declaration Generator. 

This note announces results obtained and proved in the authors' long manuscript
\cite{P1}. 
In the vocabulary of the GAIDeT taxonomy  the tasks delegated to an AI assistant (Claude, Anthropic) under the
authors' supervision are: text generation, summarizing text, proofreading and
editing, and reformatting. Nothing falls under any other heading of that
taxonomy.

The statements of the theorems and of the corollary are
reproduced verbatim from the authors' long manuscript \cite{P1}, of which this
note announces the results, with the   change of their labels; the statements
of the six problems of Section~\ref{sec:problems} are paraphrased from it.

For the remaining text of the note --- the introduction,   the
commentary on the statements, and Section~\ref{sec:strategy} --- the authors
used an AI assistant (Claude, Anthropic) to produce a draft from material
contained in the long manuscript, Section~\ref{sec:strategy} being composed as a
synthesis of material presented there in several places. The authors then
revised and rewrote that text, and the final wording is the authors'.

No mathematical content was generated by the assistant: the definitions, the
statements, the proofs, the strategy of proof described in
Section~\ref{sec:strategy}, and the choice and verification of the results are
the authors' own throughout. No figures, tables or other media were generated. No part of the note has the assistant as its source. The authors are accountable for the content of the note, including
its accuracy, integrity and originality, and for the verification of its
bibliographic references.

%% ---------------------------------------------------------------------

\end{document}